\documentclass[11pt]{article}

\usepackage{amsmath,amssymb,amsthm}
\usepackage[margin=2.5cm]{geometry}
\usepackage{array,booktabs,longtable}
\usepackage[hidelinks]{hyperref}
\usepackage{amsfonts}
\newcommand{\F}{\mathbb{F}}

\newtheorem{theorem}{Theorem}[section]
\newtheorem{lemma}[theorem]{Lemma}
\newtheorem{remark}{Remark}[section]
\newtheorem{proposition}[theorem]{Proposition}

\newtheorem{corollary}[theorem]{Corollary}
\numberwithin{equation}{section}
\newcommand{\PSL}{\mathrm{PSL}}
\newcommand{\PGL}{\mathrm{PGL}}
\DeclareMathOperator{\Fix}{Fix}
\DeclareMathOperator{\Aut}{Aut}

\allowdisplaybreaks

\date{}
\begin{document}

\title{On  block-transitive 6-designs with odd \(\lambda\)}
\author{ Rongxin Wang$^1$, Haiyan  Guan$^2$,  Yong Yang$^3$\footnote{Yang was supported by  Simons Foundation Award (No.~918096).     } \\
 {\small\it 1.  College of Mathematics and Physics, China Three Gorges University,}\\
 {\small\it  Yichang, Hubei, 443002, P. R. China}\\
 {\small\it  2. Three Gorges Mathematical Research Center, China Three Gorges University,}\\
{\small\it Yichang 443002, Hubei, China}\\
 {\small\it  3. Department of Mathematics, Texas State University, San Marcos, TX 78666, USA}\\
\date{}
 }

\maketitle

\date

	\begin{abstract}	The Cameron--Praeger conjecture asserts that no nontrivial block-transitive $6$-design exists. In this paper,   we investigate the conjecture under the assumption that \(\lambda\) is odd.  Let \(\mathcal{D}=(\mathcal{P},\mathcal{B})\) be a nontrivial block-transitive \(6\)-\((v,k,\lambda)\) design admitting a block-transitive automorphism group \(G\).   We prove that $G$ is neither of affine type, nor isomorphic to \(\operatorname{PSL}(2,q)\) or \(\operatorname{PGL}(2,q)\) for any prime power  $q$.  Moreover,  we establish that \(\lambda > 3\cdot 10^{12}\), and \(\lambda\) cannot be of   the form \(mr^{a}\) with \(m\le 2\cdot 10^{7}\) or   \(mr^{a}s^{b}\) with \(m\le 665\), where \(m,a,b\) are positive integers and \(r,s\) are distinct odd primes. Finally, if \(\lambda=rsu\) for three distinct primes \(r<s<u\), then \(r>10^{12}\).


    \medskip \noindent{\bf MR(2020) Subject Classification} 05B05, 20B25
	\end {abstract}
\section{Introduction}
    Let \(\mathcal{D}=(\mathcal{P},\mathcal{B})\) be a \(t\)-\((v,k,\lambda)\) design, where \(\mathcal{P}\) is a finite set of \(v\) points and \(\mathcal{B}\) is a set of \(k\)-subsets of \(\mathcal{P}\), called blocks, such that every set of \(t\) distinct points is contained in exactly \(\lambda\) blocks.  The complementary design of \(\mathcal{D}\) is defined as \(\overline{\mathcal{D}}=(\mathcal{P},\overline{\mathcal{B}})\), where \(\overline{\mathcal{B}}=\{\mathcal{P}\setminus B : B\in\mathcal{B}\}\). If \(v-k\geq t\), then \(\overline{\mathcal{D}}\) is also a t-design with block size \(v-k\).  A \(t\)-\((v,k,\lambda)\) design is called trivial if every $k$-subset of $\mathcal{P}$ is a block, and nontrivial otherwise.  An automorphism of \(\mathcal{D}\) is a permutation of \(\mathcal{P}\) that keeps \(\mathcal{B}\) invariant, the full automorphism group is denoted by \(\mathrm{Aut}(\mathcal{D})\), and any subgroup of \(\mathrm{Aut}(\mathcal{D})\) is called an automorphism group of \(\mathcal{D}\). If a subgroup \(G\le\mathrm{Aut}(\mathcal{D})\) acts transitively on the set of points, we say that \(\mathcal{D}\) is point-transitive; if it acts transitively on the set of blocks, we say that \(\mathcal{D}\) is block-transitive.
    
    In 1993, Cameron and Praeger \cite{CP} conjectured that no nontrivial block-transitive $6$-design exists. The conjecture later became known as the Cameron--Praeger conjecture and emerged as one of the major open problems in permutation group theory and combinatorial design theory. Recorded as Problem~11.45 in the Kourovka Notebook \cite{KN}, it is essentially a statement about the largest $t$ for which a nontrivial block-transitive $t$-design can occur: since such $5$-designs do exist, a proof would show that the upper bound is $5$.

    Progress on the conjecture has been made in several cases. Huber \cite{Hu} treated the Steiner case \(\lambda=1\) and reduced it to the groups \(\mathrm{P}\Gamma\mathrm {L}(2,p^{e})\) with \(p\in\{2,3\}\) and \(e\) an odd prime power; the recent preprint \cite{WHL} settles those remaining groups. Tan, Liu and Chen \cite{TLC} proved nonexistence for \(k\le10000\) in the almost simple case, with no restriction on \(\lambda\). Huang, Liu and Feng \cite{HLF} proved that there are no block-transitive
    $6$-$(v,k,1)$ designs with $k\mid v$. For non-Steiner designs, Wang, Huang, Zhang and Liu \cite{WHZL} proved nonexistence when \(\lambda=2\) and \(k\mid v\). In the further paper, Huang, Liu and Wang \cite{HLW2} proved that the Cameron--Praeger conjecture holds when $\lambda=2$ or $\lambda$ is an odd prime power.

    In this paper we study block-transitive $6$-$(v,k,\lambda)$ designs and  establish several new restrictions on both the structure of block-transitive automorphism groups and the arithmetic properties of \(\lambda\).    We now state the main results.
\begin{theorem}
	\label{theorem1}
Let \(\mathcal{D}=(\mathcal{P},\mathcal{B})\) be a nontrivial 6-\((v,k,\lambda)\) design with \(\lambda\) odd and \(G\leq \operatorname{Aut}(\mathcal{D})\). If $G$ is block-transitive, then $G$ cannot be of affine type, nor isomorphic to \(\operatorname{PSL}(2,q)\) or \(\operatorname{PGL}(2,q)\) for any prime power  $q$.
	 
\end{theorem}

\begin{theorem}
	\label{theorem2}
	Let $\lambda$ be an odd positive integer. There is no nontrivial block-transitive $6$-$(v,k,\lambda)$ design in any of the following cases, where $m, a, b$ are positive integers:
	\begin{enumerate}
		\item[\rm{(i)}] $\lambda \leq 3 \cdot 10^{12}$;
		\item[\rm{(ii)}] $\lambda=mr^{a}$, where $r$ is an odd prime and \(m\leq 2\cdot 10^7\);
		\item[\rm{(iii)}] \(\lambda=mr^as^b\), where $r$, $s$ are distinct odd primes, and \(m\leq 665\).
	\end{enumerate}
\end{theorem} 

\begin{remark} Theorem \ref{theorem2} shows that the Cameron--Praeger conjecture holds when $\lambda$ is an odd prime power or a product of two distinct odd prime powers.  This extends the result of Huang, Liu and Wang  \cite{HLW2} for odd prime powers.
\end{remark}

\begin{theorem}\label{theorem3}Let \(\mathcal{D}=(\mathcal{P},\mathcal{B})\) be a nontrivial 6-\((v,k,rsu)\) design with  distinct odd primes $r<s<u,$    and \(G\leq \operatorname{Aut}(\mathcal{D})\). If $G$ is block-transitive,
    then $\mathrm{PSL}(2,q)\trianglelefteq G\trianglelefteq \mathrm{P}\Gamma\mathrm{L}(2,q) $ for some prime power  $q=p^e$ with $p\in\{2,3\},$  and $r>10^{12}$.  
\end{theorem}
\begin{remark} In Theorem \ref{theorem3}, the two large primes $s$ and $u$ are unrestricted.
\end{remark}

The structure of the paper is as follows. In Section 2, we collect some preliminary results. In Section 3, we give the proof of Theorem \ref{theorem1}. The proofs of Theorem \ref{theorem2} and Theorem \ref{theorem3} are given in Section 4 and Section 5, respectively.

\section{Preliminaries}

	In this section, we first state some useful facts in design theory. First, we state the following well-known lemma without proof.
	\begin{lemma}\label{lem0}
		Let $\mathcal{D} = (\mathcal{P}, \mathcal{B})$ be a $t$-$(v, k, \lambda)$ design, then $\mathcal{D}$ is a $s$-$(v, k, \lambda_s)$ design for any $s$ with $1 \leq s \leq t$, and
		\[
		\lambda_s = \lambda \frac{\binom{v - s}{t - s}}{\binom{k - s}{t - s}}.
		\]
		In particular, if $s=0$, then $\lambda_0=\lambda {\binom{v}{t}}/{\binom{k}{t}}$.
	\end{lemma}
	Here, $\lambda_0$ means the total number of blocks, which is also denoted by $b$.    For convenience, we write $[a]_j= a(a-1)\cdot \cdot \cdot(a-j+1)$ for integers $a\geq j>0$,   and let $[a]_0=1$. Then Lemma \ref{lem0}  gives
\begin{equation}\label{eq:lambdav}
	\lambda[v]_6=b[k]_6,
\end{equation}  for a  $6$-$(v,k,\lambda)$ design.

\begin{lemma}\label{lem:orbitfix}{\rm\cite[Lemma~2.4]{TLC}}
Let $\mathcal D=(\mathcal P,\mathcal B)$ be a nontrivial $t$-$(v,k,\lambda)$ design with $t\ge j\ge1$ and $G\le\Aut(\mathcal D)$ act block-transitively on $\mathcal D$. Then for every $G$-orbit $\mathcal O$ on the $j$-subsets of $\mathcal P$ and every block $B$,
\begin{equation*}\label{eq:orbit}
\bigl|\mathcal O\cap\binom{B}{j}\bigr|=|\mathcal O|\,\frac{\binom{k}{j}}{\binom{v}{j}}.
\end{equation*}
\end{lemma}

\begin{lemma}\label{lem:fix}{\rm\cite[eq(1)]{Burness}}
	Let $L$ act transitively on a finite set $\Omega$ and let $\omega\in\Omega$. For $x\in L$ let $\Fix_\Omega(x)$ be the set of fixed points of $x$ in $\Omega$, and for $P\le L$ let $\Fix_\Omega(P)=\bigcap_{g\in P}\Fix_\Omega(g)$. Then, for $x\in L$,
	\begin{equation*}\label{eq:fix1}
		|\Fix_\Omega(x)|=\frac{|C_L(x)|\cdot|x^L\cap L_\omega|}{|L_\omega|}\le|C_L(x)|,
	\end{equation*}
	and, for $P\le L$,
	\begin{equation*}\label{eq:fix2}
		|\Fix_\Omega(P)|=\frac{|N_L(P)|}{|L_\omega|}\cdot\bigl|\{Q\le L_\omega:\ Q\ \text{is $L$-conjugate to } P\}\bigr|.
	\end{equation*}
\end{lemma}

We now collect the lemmas on $6$-designs needed below.

\begin{lemma}\label{lemma2.1}
	Let $\mathcal D=(\mathcal P,\mathcal B)$ be a nontrivial $6$-$(v,k,\lambda)$ design, then $7\leq k \leq v-7,$ and its complementary  design $\overline{\mathcal{D}}$ is also a nontrivial $6$-design. Moreover, if $G\leq Aut(\mathcal D)$ is block-transitive, then $G$  is  block-transitive on $\overline{\mathcal{D}}.$
\end{lemma}

\begin{proof} If $k=6,$ then $\mathcal B$ contains all the $6$-subsets of $\mathcal P,$ a contradiction. thus $k\geq 7.$ By \cite[Exercise~1.39]{HP},  its complementary  design $\overline{\mathcal{D}}$ is  a   $s$-$(v,v-k, \overline{\lambda})$ design,  here  $$\overline{\lambda}= \sum_{i=0}^s (-1)^i \binom{s}{i}\lambda_i,$$  and $2\leq s\leq \min\{6,v-k\}.$ If $ v-k\leq 6,$  we set $s=v-k,$ then every $(v-k)$-subset of $\mathcal P$ contained in $\overline{\lambda}$ blocks of $\overline{\mathcal{D}},$ which implies that $v-k$-subset of $\mathcal P$ contained in $\overline{\lambda}$ blocks of $ \mathcal{D} ,$ contrary to nontriviality. Thus $v-k\geq 7.$  The block-transitivity of $G$ on $\overline{\mathcal{D}}$ is obvious.
\end{proof}

\begin{lemma}\label{lem:rcw}{\rm\cite[Theorem 1]{RCW}}
	Let $\mathcal D$ be a nontrivial $6$-$(v,k,\lambda)$ design with $b$ blocks. Then
	\begin{equation*}\label{eq:rcw}
		b\ge\binom{v}{3},\qquad [k]_6\le 6\lambda(v-3)(v-4)(v-5),
	\end{equation*}
\end{lemma}
\begin{proof}
	The first inequality is the Ray--Chaudhuri--Wilson bound \cite{RCW}. By Lemma~\ref{lem0}, we have $\frac{\lambda[v]_6}{[k]_6}=b\ge\binom{v}{3}=\frac{[v]_3}{6},$ thus $[k]_6\le6\lambda[v]_6/[v]_3=6\lambda(v-3)(v-4)(v-5)$.
\end{proof}

\begin{lemma}\label{lem:2sub}
    Let $\mathcal{D}=(\mathcal{P},\mathcal{B})$ be a nontrivial $6$-$(v,k,\lambda)$ design with $\lambda$ odd. If $P\le\Aut(\mathcal D)$ is a $2$-subgroup stabilizing a $6$-subset $S\subseteq\mathcal P$, then $P$ fixes a block containing $S$.
\end{lemma}
\begin{proof}
Let $\mathcal B_S=\{B\in\mathcal B:S\subseteq B\}$, then $|\mathcal B_S|=\lambda$. Since $P$ stabilizes $S$, it fixes $\mathcal B_S$, and every $P$-orbit on $\mathcal B_S$ has length a power of $2$. The orbits of length $>1$ are even, hence
\[
|\mathcal B_S|\equiv|\Fix_{\mathcal B_S}(P)|\pmod 2.
\]
As $\lambda$ is odd, $|\Fix_{\mathcal B_S}(P)|\neq 0$. Hence $P$ fixes a block containing $S$.
\end{proof}

\begin{lemma}\label{lem:inv}
    Let $\mathcal{D}=(\mathcal{P},\mathcal{B})$ be a nontrivial $6$-$(v,k,\lambda)$ design with $\lambda$ odd. If $g\in\Aut(\mathcal D)$ is an involution with $|\Fix_{\mathcal P}(g)|\le2$ and $f=|\Fix_{\mathcal B}(g)|$, then
    \begin{equation*}\label{eq:inv}
    \binom{\lfloor v/2\rfloor}{3}\le f\binom{\lfloor k/2\rfloor}{3}.
    \end{equation*}
\end{lemma}

\begin{proof} If $|\Fix_{\mathcal{P}}(g)|\leq 1,$ then $g$ has $\lfloor v/2\rfloor$  orbits of length $2$ on $\mathcal{P},$ thus $|\Fix_{\mathcal{P}^{\{6\}}}(g)|= \binom{\lfloor v/2\rfloor}{3},$ here $\mathcal{P}^{\{6\}}$ is the set of all $6$-subsets of $\mathcal{P}.$ If $|\Fix_{\mathcal{P}}(g)|=2,$ then $$|\Fix_{\mathcal{P}^{\{6\}}}(g)|= \binom{  (v-2)/2 }{3}+\binom{  (v-2)/2 }{2}=\binom{v/2 }{3}.$$ Therefore  $|\Fix_{\mathcal{P}^{\{6\}}}(g)|= \binom{\lfloor v/2\rfloor}{3} $ for both cases. By Lemma \ref{lem:2sub}, Lemma~\ref{lem:inv} holds.
\end{proof}

We shall use two consequences of the incidence matrix between fixed blocks and point-pairs. In these arguments, $I_d$ and $J_d$ denote the identity and all-one matrices of order $d$. 
For vectors \(u=(u_1,\dots,u_n)^{\mathrm T}\) and \(w=(w_1,\dots,w_n)^{\mathrm T}\) over \(\mathbb F_2\), put
\[
u\cdot w=\sum_{i=1}^{n}u_iw_i,\qquad
u\circ w=(u_1w_1,\dots,u_nw_n)^{\mathrm T},
\]
where the sum in \(u\cdot w\) is taken modulo \(2\). Thus \(u\cdot w\) is the inner product over \(\mathbb F_2\), and \(u\circ w\) is the Hadamard product.

\begin{lemma}\label{lemma2.7}
    Let $\mathcal{D}=(\mathcal{P},\mathcal{B})$ be a $6$-$(v,k,\lambda)$ design with $\lambda$ odd, and let $g\in Aut(\mathcal{D})$ be an involution with $|\Fix_{\mathcal{P}}(g)|\leq 1$. Put $n=\lfloor v/2\rfloor$. If $n>4$ is even,  $|\Fix_{\mathcal{B}}(g)|=n$, and $C_{Aut(\mathcal{D})}(g)$ is transitive on the orbits of length $2$ on $\mathcal{P}$, then $\mathcal{D}$ is trivial.
\end{lemma}

\begin{proof}
Suppose that $\mathcal{D}$ is nontrivial. Let $\pi_1,\dots,\pi_n$ be the orbits of length $2$ on  $\mathcal{P},$  and  $\Fix_{\mathcal{B}}(g)=\{B_1,B_2,\dots,B_n\} .$   Put
\[
u_{ij}=
\begin{cases}
1,&\pi_j\subseteq B_i,\\
0,&\text{otherwise},
\end{cases}
\]
and let $A $ be the $n\times n$ matrix over $\F_2$ whose $(i,j)$-entry is $u_{ij} $. Put $r=\lfloor k/2\rfloor$. For $1\leq i\leq n,$ $|\Fix_{\mathcal{P}}(g)|\leq 1$ implies that $|\Fix_{B_i}(g)|\leq 1,$ thus $B_i$ contains exactly \(r=\lfloor k/2\rfloor\) orbits of length $2$ on $\mathcal P$, hence   \(\sum_{j=1}^n u_{ij}=r\) and   \(\sum_{i=1}^n\sum_{j=1}^n u_{ij}=nr\).  Since $C_{\Aut(\mathcal D)}(g)$ is transitive on the set $\{\pi_1,\dots,\pi_n\}$, $$\sum_{i=1}^n u_{i1}=\sum_{i=1}^n u_{i2}=\dots=\sum_{i=1}^n u_{in},$$  it follows that  \(\sum_{i=1}^n u_{ij}=r\) for each  $1\leq j\leq n.$

Let $u_1,\dots,u_n$ be the columns of $A$. For \(i\ne j\), let $B_{ij} $ be the set of   blocks containing \(\pi_i\cup\pi_j\). Then $|B_{ij}|=  \lambda_4 $ and $g$ fixes $B_{ij} $ setwise. Thus 
\[
u_i\cdot u_j\equiv\lambda_4\pmod 2,
\] 
for $g$ has  $u_i\cdot u_j$ fixed blocks in $B_{ij}.$

For a fixed $i$, 
\[
\sum_{j\ne i}u_i\cdot u_j
=u_i\cdot\Bigl(\sum_{j\ne i}u_j\Bigr)
=u_i\cdot(r\mathbf 1-u_i)=r^{2}-r\equiv0 \ (mod\ 2),
\]
hence $(n-1)\lambda_4 -( r^{2}-r) \equiv0 \ (mod\ 2).$ Let $M=A^TA=(m_{ij}),$ then 
\[
m_{ij}=
\begin{cases}
u_{i}\cdot u_{i},&i=j.\\
u_i\cdot u_j,&i\neq j.
\end{cases}
\]
Since $n$ is even, the congruence above gives $\lambda_4$ is even, hence $u_i\cdot u_j\equiv0\pmod2$ for $i\ne j$. Since $u_i\cdot u_i=r$, we obtain 
\begin{equation}\label{eq:c1}
A^{\mathsf T}A=(r\bmod2)I .
\end{equation}
Similarly, for distinct $i,j,s$, 
\begin{equation}\label{eq:c2}
\sum_{l=1}^n u_{li}u_{lj}u_{ls}-\lambda \equiv 0 (mod\ 2),
\end{equation}
then $\sum_{l=1}^n u_{li}u_{lj}u_{ls} \equiv 1 \ (mod\ 2)$ for $\lambda$ is odd.

First we suppose that $r$ is odd. By (\ref{eq:c1}), $u_1,\dots,u_n$ form an orthonormal basis of  $\F_2^n$. For every vector $w\in \F_2^n,$ let $w=\sum_{i=1}^nc_iu_i$, $c_i\in \F_2,$  then  $c_i=w\cdot u_i$, thus $w=\sum_{i=1}^n(w\cdot u_i)u_i$.  This implies that 
$$u_i\circ u_j=\sum_{s=1}^n((u_i\circ u_j)\cdot u_s)u_s=\sum_{s=1}^n(\sum_{l=1}^n u_{li}u_{lj}u_{ls})u_s ,$$ here $i\neq j.$
If $s\in\{i,j\}$, then $\sum_{l=1}^n u_{li}u_{lj}u_{ls}=\sum_{l=1}^n u_{li}u_{lj}\equiv0\pmod2$, and if $s\notin\{i,j\}$, then $\sum_{l=1}^n u_{li}u_{lj}u_{ls}\equiv1\pmod2$, thus $u_i\circ u_j=\sum_{m\ne i,j}u_m=(1,1,\dots,1)^T-u_i-u_j.$
Thus \(u_{si}  u_{sj}=1+u_{si}+u_{sj}\) for $1\leq s\leq n.$ If  \(u_{si}  =u_{sj}=0,\) then $0=1,$ a contradiction. Thus a row cannot have zeros in two different columns. Since \(i,j\) are arbitrary, each row has at most one zero. Thus   \(\sum_{j=1}^n u_{ij}\geq n-1\), then $r\geq n-1,$  
   which implies \(v-k\le3\), contrary to Lemma~\ref{lemma2.1}.

Now suppose that \(r\) is even. By equation \eqref{eq:c1}, \(A^{\mathrm{T}}A=0\), then every two columns of \(A\) are orthogonal. Thus the column space \(U=\operatorname{span}\{u_1,\dots,u_n\}\) satisfies \(U\subseteq U^\perp\), and therefore \(\dim U\le n/2\). Fix $i$, and let $A_i$ be obtained by removing column $i$ from $A$. Equations \eqref{eq:c1} and \eqref{eq:c2} give 
\[
A_i^{\mathrm T}\operatorname{diag}(u_i)A_i=J_{n-1}+I_{n-1},
\]
where \(\operatorname{diag}(u_i)\) is the \(n\times n\) diagonal matrix whose diagonal entries are \(u_{1i},\dots,u_{ni}\) and whose off-diagonal entries are \(0\). The matrix on the right has rank $n-2$ over $\F_2$. Because $\operatorname{rank}( A_i^{\mathrm T}\operatorname{diag}(u_i)A_i ) \leq \operatorname{rank}(A_i)\leq \dim U \leq n/2.$  Hence $n-2\leq n/2$, contradicting $n>4.$
\end{proof}

\begin{lemma}\label{lemma2.8}
Let $\mathcal{D}=(\mathcal{P},\mathcal{B})$ be a $6$-$(v,k,\lambda)$ design with $\lambda$ odd and $\lambda_4$ even, and let $g\in Aut(\mathcal{D})$ be an involution with $|\mathrm{Fix}_\mathcal{P}(g)|\le1$. Put $n=\lfloor v/2\rfloor$, and let $f=|\mathrm{Fix}_\mathcal{B}(g)|$. If $n>4$ is even and $C_{\Aut(\mathcal D)}(g)$ is transitive on the orbits of length $2$ on $\mathcal{P}$, then $f\Bigl\lfloor\frac{k}{2}\Bigr\rfloor\ge n(n-2).$
\end{lemma}

\begin{proof}
Let $\pi_1,\dots,\pi_n$ be the orbits of length $2$ on $\mathcal{P}$, $\Fix_{\mathcal{B}}(g)=\{B_1,\dots,B_f\}$. Put
\[
u_{ij}=
\begin{cases}
1,&\pi_j\subseteq B_i,\\
0,&\text{otherwise},
\end{cases}
\]
and let $A $ be the $f\times n$ matrix over $\F_2$ whose $(i,j)$-entry is $u_{ij} $. Put $r=\lfloor k/2\rfloor$. For $1\le i\le f$, $|\Fix_{\mathcal{P}}(g)|\le1$ implies that $|\Fix_{B_i}(g)|\le1$, thus $B_i$ contains exactly $r=\lfloor k/2\rfloor$ orbits of length $2$ on $\mathcal{P}$, hence $\sum_{j=1}^n u_{ij}=r$ and $\sum_{i=1}^f\sum_{j=1}^n u_{ij}=fr$. Since $C_{\Aut(\mathcal{D})}(g)$ is transitive on the set $\{\pi_1,\dots,\pi_n\}$, it follows that $\sum_{i=1}^f u_{ij}=c$ for each $1\le j\le n$, where $c=fr/n$.

Let $u_1,\dots,u_n$ be the columns of $A$. For $i\ne j$, the blocks containing $\pi_i\cup\pi_j$ are $\lambda_4$ in number, and $g$ pairs up the non-fixed ones, thus
\[
u_i\cdot u_j -\lambda_4 \equiv0\pmod 2, 
\]
and for distinct $i,j,s$, we have 
\[
\sum_{a=1}^f u_{ai}u_{aj}u_{as}-1\equiv 0 \ (mod\ 2)
\]
Fix $i,$ and delete column $i$ and all rows with $u_{li}=0$. The resulting matrix $A_i$ has $c$ rows and satisfies
\[
A_i^{\mathrm T}A_i=J_{n-1}+I_{n-1}.
\]
 Since
$\operatorname{rank}(A_i^{\mathrm T}A_i)\le \operatorname{rank}(A_i)\le c,$ we obtain \(c=\frac{fr}{n}\ge n-2\), for $\operatorname{rank}(J_{n-1}+I_{n-1})=n-2$  over $\F_2.$ 
\end{proof}

A basic reduction of the Cameron--Praeger conjecture is due to Cameron and Praeger \cite[Theorem~2.1]{CP}: if $G\le\Aut(\mathcal D)$ acts block-transitively on a $t$-$(v,k,\lambda)$ design $\mathcal D$ with $t\ge2$, then $G$ is $\lfloor t/2\rfloor$-homogeneous on the points. Thus every nontrivial block-transitive $6$-design is $3$-homogeneous, and therefore the conjecture reduces to the study of finite $3$-homogeneous permutation groups.  According to \cite[Lemma~2.2]{TLC} and \cite[Theorem~2.1,Proposition~2.4]{CP}, we have the following list.

\begin{lemma}\label{lem:3hom}
	Let $\mathcal D=(\mathcal P,\mathcal B)$ be a nontrivial $6$-$(v,k,\lambda)$-design,      $G\le\Aut(\mathcal D)$ act block-transitively on $\mathcal D$, and $\alpha \in \mathcal P$. Then   one of the following holds.

	\noindent$(1)$ $\mathrm{PSL}(2,q)\trianglelefteq G\trianglelefteq \mathrm{P}\Gamma\mathrm{L}(2,q)$ with $v=q+1$, $q>3$ a prime power; moreover, if $q$ is odd and $G=\mathrm{PSL}(2,q)$, then $q\equiv3\pmod4$;

	\noindent$(2)$ $G=\mathrm{AGL}(d,2)$ with $v=2^{d}\ge4$;

	\noindent$(3)$ $G\cong\mathrm{AGL}(1,8)$, $\mathrm{A}\Gamma\mathrm{L}(1,8)$ or $\mathrm{A}\Gamma\mathrm{L}(1,32)$;

	\noindent$(4)$ $G_\alpha\cong A_7$ with $v=2^4$.
\end{lemma}

\begin{lemma}\label{lemma2.10}{\rm\cite[Lemma~2.1]{GZ}}
    $\PSL(2,q)$ contains a unique conjugacy class of involutions. For $q$ even, the centralizer of an involution of $\PGL(2,q)$ is a Sylow $2$-subgroup. For $q$ odd, the centralizer in $\PGL(2,q)$ of an involution is dihedral of order $2(q+1)$ or $2(q-1)$, and the centralizer in $\PSL(2,q)$ of this involution is dihedral of half the size.
\end{lemma}

  In the rest of this paper,    we always let $\nu_s(n)$ be the largest integer $l$ with $s^{l}\mid n, $  and denote $n_s=s^{\nu_s(n)}$ be the $s$-part of $n,$   here $n$ is a positive integer and $s$ is a prime.

\section{Proof of Theorem \ref{theorem1}}

In this section $\lambda$ is odd. We first exclude the affine case in Proposition~\ref{p4.1},  and then treat the  projective groups.

\begin{proposition}\label{p4.1}
    Let $\mathcal{D}=(\mathcal{P},\mathcal{B})$ be a nontrivial $6$-$(v,k,\lambda)$ design with $\lambda$ odd and $G\leq\Aut(\mathcal{D})$. If $G$ is block-transitive, then $G$ is not of affine type.
\end{proposition}

\begin{proof} Suppose to the contrary that $G$ is of affine type, then $G=\mathrm{AGL}(d,2)$ acts on $V=\F_2^{d}$ with $d\geq2,$ or is one of the exceptional groups of degree $8$, $16$ and $32$ by Lemma~\ref{lem:3hom}. 
		
(i) Since $v\ge14$ by Lemma~\ref{lemma2.1}, we have $d\ge4$. Let $e_1,e_2,\dots,e_d$ be a basis of $V$ and $V_j=\langle e_1, e_2,\dots,e_j\rangle$ be the subspace spanned by $e_1,e_2,\dots,e_j,$ for $j=1,2,\dots,d.$ Let $P$ be the group generated by the linear maps $e_j\mapsto e_j+\sum_{i<j}a_{ij}e_i$ with $a_{ij}\in\F_2$ and the translations $x\mapsto x+v$ with $v\in V_1$. Then $P$ is a $2$-subgroup of $G$ whose orbits are
    \[
    V_1,\ V_2\setminus V_1,\dots,\ V_d\setminus V_{d-1}
    \]
    of lengths $2,2,4,\dots,2^{d-1}$. Thus $P$ stabilizes the $6$-set $S=V_3\setminus V_1$, hence there is a block $B\in \mathcal{B} $ containing $S$, such that $B^P=B$ by Lemma~\ref{lem:2sub}.  

    Replace the design and $B$ by their complements if necessary. We still write $B$ for the new block and $k$ for its size, so $7\le k\le v/2$. The new $\lambda$ need not be odd, but the orbit identity of Lemma~\ref{lem:orbitfix} still applies. Since $B$ is fixed by $P$, it is a union of $P$-orbits on $\mathcal{P}$, it implies that $k$ is even. Now We claim that $B$ is contained in an affine subspace $W$ with
   $ |W|\le 2k,$ and $ |W|\le v/2 .$
    If $V_d\setminus V_{d-1}\subseteq B$, then $k\ge v/2$, thus $k=v/2$ and $B=V_d\setminus V_{d-1}$, hence  a coset of $V_{d-1}$ is as required. Otherwise, let $V_j\setminus V_{j-1}$ be the largest orbit contained in $B$. Then $B\subseteq V_j$ and $2^{j-1}\le k$. Hence $W=V_j$ is as required. 

    For the characteristic of $V$ is $2$, every three points of $V$ lie in a unique affine plane. Since $G$ is $3$-homogeneous, the affine planes form a single $G$-orbit $\mathcal O$. Every plane contains four triples, hence $|\mathcal O|\binom{4}{3}=\binom{v}{3}$. Let $a_4(B)=|\mathcal O\cap\binom{B}{4}|$. By Lemma~\ref{lem:orbitfix} with $j=4$,
    \begin{equation}\label{eq:4.2}
    a_4(B)=|\mathcal O|\,\frac{\binom{k}{4}}{\binom{v}{4}}=\frac{\binom{k}{4}}{v-3}.
    \end{equation}

    Let $B^m=\{(a_1,a_2,\dots ,a_m): a_i\in B ,i=1,2,\dots ,m\} $ for a positive integer $m,$ $E(B)=\{(a_1,a_2,a_3,a_4)\in B^4:a_1+a_2+a_3+a_4=0  \}$. 
    Then $(a_1,a_2,a_3,a_4)\in E(B)$ if and only if $(a_1,a_2,a_3,a_4)$
    is $(a,a,a,a),$   $(a,a,b,b)$ with $a\ne b$, or $\{a_1,a_2,a_3,a_4\}$ form an affine plane. Thus
	\begin{equation}\label{eq:4.3}
		|E(B)|=k+\binom{4}{2}\binom{k}{2}+4!\cdot \,a_4(B)=3k^2-2k+\frac{[k]_4}{v-3}.
	\end{equation}
	For $l\in V,$ let $n_l=|\{(a_1,a_2)\in B^{2}:a_1+a_2=l\}|$. Then $\sum_{l\in V}n_l=k^2$, and the equation $a_1+a_2+a_3+a_4=0$ is equivalent to $a_1+a_2=a_3+a_4$ for $\operatorname{char}V=2$, hence
	\[
	|E(B)|=\sum_{l\in V}\bigl|\{(a_1,a_2)\in B^{2}:a_1+a_2=l\}\bigr|\bigl|\{(a_3,a_4)\in B^{2}:a_3+a_4=l\}\bigr|=\sum_ln_l^2.
	\]

    Let $U=\{x-y:x,y\in W\}$ be the direction space of $W$. Then $W=w+U$ for $w\in W$, and $|U|=|W|$. Since $B\subseteq W$,   $a_1+a_2\in U$, hence $n_l=0$ for $l\notin U$. According to the Cauchy--Schwarz inequality,
    \begin{equation}\label{eq:4.4}
   | E(B)|=\sum_{l\in V} n_l^2=\sum_{l\in U} n_l^2\ge\frac{1}{|U|}\Bigl(\sum_{l\in U } n_l\Bigr)^2=\frac{k^4}{|W|}.
    \end{equation}
    Combining   equations \eqref{eq:4.3} and \eqref{eq:4.4}, we have
    \[
    \frac{k^4}{|W|}<3k^2+\frac{k^4}{v}\le3k^2+\frac{k^4}{2|W|}.
    \]
    hence $k^2<6|W|\le12k$ and $k\in\{8,10\}$.

    By equation \eqref{eq:4.2},  $v-3\mid\binom{k}{4}$, then $2^{d}-3\le\binom{10}{4}=210$ and $d\le7$, thus $2^{d}-3\in\{13,29,61,125\}$. Since $\binom{k}{4}\in\{70,210\}$ and none of $13,29,61,125$ divides $70$ or $210$, a contradiction.

    (ii) Next we consider the exceptional groups of degree $8$, $16$ and $32$. If $v=8$, then $7\le k\le v-7=1$, which is impossible. 	If $v=16$, then $G=2^4{:}A_7$ and $7\le k\le9$. Here $13\nmid[k]_6$ and $13\mid[16]_6$. From $b[k]_6=\lambda[16]_6$ we get $13\mid b$. Since $b\mid|G|$, this implies $13\mid|G|$, a contradiction. If $v=32$, then $G=\mathrm{A}\Gamma\mathrm{L}(1,32)$ and $7\le k\le25$. Here $29\nmid[k]_6$ and $29\mid[32]_6$. From $b[k]_6=\lambda[32]_6$ we get $29\mid b$. Since $b\mid|G|$, this implies $29\mid|G|$, a contradiction.
\end{proof}

\begin{proposition}\label{p4.2}  
    Let $\mathcal{D}=(\mathcal{P},\mathcal{B})$ be a nontrivial $6$-$(v,k,\lambda)$ design with $\lambda$ odd and $G\leq\Aut(\mathcal{D})$. If $G$ is block-transitive, then $G$ is neither $\PSL(2,q)$ nor $\PGL(2,q).$
\end{proposition}

\begin{proof}
     Suppose to the contrary that $G$ is $\PSL(2,q)$ or $\PGL(2,q), $ and $\mathcal{P}=\mathrm{PG}(1,q),$ then $v=q+1.$ By Lemma~\ref{lemma2.1}, $q+1\ge14$. Let $H=G_B$ and $h=|H|$. Since $b=|G|/h$ and $b\ge\binom{q+1}{3}$, we have $h\le3$ when $G=\PSL(2,q)$ with $q$ odd, and $h\le6$ when $G=\PGL(2,q)$. When $q$ is even, $\PSL(2,q)=\PGL(2,q)$, so this case is included in the $\PGL(2,q)$ case.
    
     We first consider $G=\PSL(2,q)$ with $q$ odd. Then $h\le3$. Let $g\in G$ be an involution.  By Lemma~\ref{lem:3hom}, $q\equiv3\pmod4$, then $-1\notin(\F_q^\times)^2$. By~\cite[Theorem~2]{CMOT}, we have $|\Fix_{\mathcal P}(g)|=0$ and $g$ has $(q+1)/2$ orbits of length $2$. Let $S$ be a $6$-subset of $\mathcal{P},$ containing three  orbits of length $2,$ then  $S^g=S$. By Lemma~\ref{lem:2sub}, there is a block $B$ with $S\subseteq B$ and $g\in H$, then $2\mid h$. It  follows that $H=\langle g\rangle$ for $h\leq 3$. Hence $g^G\cap H=\{g\}$. By Lemma~\ref{lemma2.10} and \cite[Lemma~10]{CMOT}, $|C_G(g)|=q+1$, and $C_G(g)$ is transitive on the orbits of length $2$ of $g$. Since $C_G(g)\le C_{\Aut(\mathcal D)}(g)$, the group $C_{\Aut(\mathcal D)}(g)$ is also transitive on the orbits of length $2$ of $g$. Then Lemma~\ref{lem:fix} gives $|\Fix_{\mathcal B}(g)|=(q+1)/2$. Since $|\Fix_{\mathcal B}(g)|$ is even, Lemma~\ref{lemma2.7} shows that $\mathcal D$ is trivial, a contradiction.

     Next we suppose that $G=\PGL(2,q),$ where $h\le6$,  and  divide our discussion into three cases.  Let $\sigma,\tau \in\PGL(2,q)$ be the fractional linear transformations on $\mathrm{PG}(1,q)=\F_q\cup\{\infty\}$ defined by $\sigma(z)=-z$, $\tau(z)=z^{-1},$ $z\in \mathrm{PG}(1,q), $ with the usual conventions
that $\sigma(\infty)=\infty$, $\tau(0)=\infty$, and
$\tau(\infty)=0$.
    
     (i) $q\equiv1\pmod4.$ Let $i\in\F_q$ with $i^2=-1$.  Let $\delta(z)=iz,$ $z\in \mathrm{PG}(1,q), $ then $\delta$ and $\tau$ generate a dihedral group of order $2^3$ stabilizing $\{0,\infty,1,-1,i,-i\}$, then $8\mid h$ by Lemma~\ref{lem:2sub}, contradicting $h\le6$.

     (ii) $q\equiv3\pmod4.$ Let $P=\langle \sigma,\tau\rangle$. Then $P\cong C_2^2$ has exactly two orbits of length $2$ on $\mathcal{P}$, namely $\{0,\infty\}$ and $\{1,-1\}$. All remaining orbits have length $4$. Let $S$ be the union of $\{0,\infty\}$ and a $4$-orbit. Then $|S|=6$ and $S^P=S$. By Lemma~\ref{lem:2sub}, there is a block $B$ with $S\subseteq B$ and $P\le H$, hence $4\mid h$. Since $h\le6$, we have $h=4$ and $H=P$.
  
     Let $\rho(z)=-1/z$ and put $g=\rho$. Since $q\equiv3\pmod4$, $|\{z\in\F_q:z^2=-1\}|=0$. Hence $|\Fix_{\mathcal P}(g)|=0$, while $\{0,\infty\}\subseteq\Fix_{\mathcal P}(\sigma)$ and $\{1,-1\}\subseteq\Fix_{\mathcal P}(\tau)$. Thus $g$ is the unique nonsplit involution in $P$, and $g^G\cap P=\{g\}$. By Lemma~\ref{lemma2.10}, $C_G(g)$ is dihedral of order $2(q+1)$. By \cite[Lemma~8]{COT}, $C_G(g)$ has one orbit of length $q+1$ on $\mathrm{PG}(1,q)$, hence $C_G(g)$ is transitive on $\mathrm{PG}(1,q)$. Since $|\Fix_{\mathcal P}(g)|=0$, every orbit of $g$ has length $2$. Hence $C_G(g)$ is transitive on the orbits of length $2$ on $\mathcal{P}$. Since $C_G(g)\le C_{\Aut(\mathcal D)}(g)$, $C_{\Aut(\mathcal D)}(g)$ is also transitive on these orbits. We have $|\Fix_{\mathcal B}(g)|=(q+1)/2$ by Lemma~\ref{lem:fix}. Since $|\Fix_{\mathcal B}(g)|$ is even, Lemma~\ref{lemma2.7} shows that $\mathcal D$ is trivial, a contradiction.

    (iii) $q$ is even. Then every involution $g\in G$ is unipotent. Hence $|\Fix_{\mathcal P}(g)|=1$, and $g$ has $q/2$ orbits of length $2$ on $\mathcal{P}$.  Let $S$ be a $6$-subset of $\mathcal{P},$ containing three  orbits of length $2$ on $\mathcal P$, then  $S^g=S$. By Lemma~\ref{lem:2sub}, there is a block $B$ with $S\subseteq B$ and $g\in H$, then $2\mid h$. Since $h\le6$, we have $h\in\{2,4,6\}$.
    
    If $h=4$, then $H$ is a $2$-subgroup of $G$, hence it lies in a Sylow $2$-subgroup of $G$. Every Sylow $2$-subgroup of $G$ is conjugate to the translation group $\{z\mapsto z+a:a\in\F_q\}\cong C_2^e$, hence $H\cong C_2^2$. Every nonidentity element of \(H\) fixes the same point and no other point. Thus \(H\) has at most one fixed point. All other orbits of \(H\) have length \(4\).  Then \(k\equiv0\) or \(1\pmod4\) for the block $B$ is a union of $H$-orbits. Thus \(\nu_2([k]_6)\ge6\). On the other hand, $[k]_6=\lambda h(q-2)(q-3)(q-4) $ by Lemma~\ref{lem0}, which is a contradiction for \(\nu_2(h(q-2)(q-3)(q-4)) =2+1+2=5\).

    If $h=2$, then $H\cong C_2$ has one involution. If $h=6$, then $H$ is $C_6$ or $S_3$. By Lemma~\ref{lemma2.10}, the centralizer of an involution of $G$ is a Sylow $2$-subgroup. If $a\in G$ had order $6$, then $a^3$ would be an involution and $a\in C_G(a^3)$, a contradiction. Then $G$ has no element of order $6$. Thus $H\cong S_3$, which has three involutions. For an involution $g\in H$. 	Since $q$ is even, $G=\PSL(2,q)$. By Lemma~\ref{lemma2.10}, all involutions of $G$ are conjugate and $C_G(g)$ is a Sylow $2$-subgroup. As $|G|=q(q^2-1)$ and $q^2-1$ is odd, we have $|C_G(g)|=q$. Then we may take $g:z\mapsto z+1$. Then $C_G(g)=\{z\mapsto z+a:a\in\F_q\}$, which is transitive on the orbits of length $2$ on $\mathcal P$. Since $C_G(g)\le C_{\Aut(\mathcal D)}(g)$, the group $C_{\Aut(\mathcal D)}(g)$ is also transitive on these orbits. Since $|g^G\cap H|=1$ when $h=2$ and $|g^G\cap H|=3$ when $h=6$, Lemma~\ref{lem:fix} gives $|\Fix_{\mathcal B}(g)|=\frac{|C_G(g)|\,|g^G\cap H|}{h}=q/2$ in both cases. As $|\Fix_{\mathcal B}(g)|$ is even, Lemma~\ref{lemma2.7} shows that $\mathcal D$ is trivial, a contradiction.
\end{proof}

\noindent\textbf{\bf Proof of Theorem \ref{theorem1}.}  It follows from Propositions \ref{p4.1} and \ref{p4.2}.
$\hfill\square$

\section{Proof of Theorem \ref{theorem2}}

Now we study the remaining projective groups. Throughout the rest of the paper we assume the following:
	
	\medskip
	
   {\bf Hypothesis} \,\,
    Let $\mathcal{D}=(\mathcal{P},\mathcal{B})$ be a nontrivial \(6\)-\((v,k,\lambda)\) design admitting a block-transitive automorphism group $G$, where $\lambda$ is odd, $\mathcal{P}=\mathrm{PG}(1,q)$, and $\PSL(2,q)\le G\le\mathrm{P}\Gamma\mathrm{L}(2,q)$ with $q=p^e$, $p$ prime and $e$ a positive integer, and $10000<k\le q-6$. Let
	\[
	K=G\cap\PGL(2,q),\qquad
	\epsilon=
	\begin{cases}
		1,&K=\PGL(2,q),\\
		2,&K=\PSL(2,q), q\ odd.
	\end{cases}
	\]
	 Let $t$ be the number of $K$-orbits on blocks, $H=K_B$ for a block $B$,   $h=|H|$ and $\theta=\epsilon h/t$.
\medskip

We first give several divisibility relations for later use in proving the final result.
       \begin{lemma}\label{tkq}  Suppose that the Hypothesis holds, then the following hold.
       \begin{itemize}
           \item [$(1)$]$q-2\mid t[k]_4,$
           \item [$(2)$]$(q-2)(q-3)\mid t[k]_5,$
           \item [$(3)$]$(q-2)(q-3)(q-4)\mid t[k]_6.$
       \end{itemize}
    \end{lemma}  
	 \begin{proof} Since $K\trianglelefteq G$, every $K$-orbit on blocks has length $|K|/h$, here  $|K|=q(q^2-1)/ \epsilon,$ then $b=t|K|/h$. By Lemma~\ref{lem:rcw}, $b\ge\binom{q+1}{3}$,   then
		$\theta=\frac{\epsilon h}{t}\le6.$ 
   By Lemma \ref{lem:3hom} , $v=q+1.$  According to Lemma \ref{lem:rcw}, we have
    \begin{equation}\label{eq:5.2}
	    [k]_6=\lambda\theta(q-2)(q-3)(q-4), \quad
		\lambda_4=\frac{t[k]_4}{\epsilon h(q-2)},\quad
		\lambda_5=\frac{t[k]_5}{\epsilon h(q-2)(q-3)}.
	\end{equation}	
	Then the result follows for $\lambda_4$, $\lambda_5$ and $\lambda_6$ are integers. 
	  \end{proof}

    \begin{lemma}\label{lemma5.1}  Suppose that the Hypothesis holds, then $3\le t$ and $t\mid e$. In particular,   $t$ is odd if $q$ is even,  and $t$ is not a power of $2$ if $q$ is odd. 
    \end{lemma}

    \begin{proof} Note that
        $K$ is the kernel of the field-automorphism projection of $G,$ then the group $G/K$ is a subgroup of the cyclic group of order $e,$ and $G$ acts transitively on the $t$ orbits of $K$, thus $t\mid e$. If $t=1$, then $K$ is transitive on blocks, contradicting Proposition~\ref{p4.2}. Hence $t\ne1$.

       (i) Suppose that $q$ is even, then $K=\PGL(2,q).$   Let $g\in K$ be an involution. Then $g$  has one fixed point and $q/2$ orbits of length $2$ on $\mathcal{P}$. Let $S$ be the union of three of these orbit, then $|S|=6$ and $S^g=S$. By Lemma~\ref{lem:2sub}, there is a block $B\in \mathcal{B}$ such that $S\subseteq B$ and $B^g=B$, then $2\mid h$. Let $h_2=2^u$ be the $2$-part of $h$. A Sylow 2-subgroup of $K_B$ has at most one fixed point and all other orbits of length \(2^u\) for  any involution in $K$   has one fixed point,  thus \(k\equiv0\) or \(1\pmod{2^u}\).
  Since $\nu_2((q-2)(q-3)(q-4))=3$, equation \eqref{eq:5.2} gives 
        \begin{equation}\label{eq:5.4}
            \nu_2([k]_6)=3+u-\nu_2(t).
        \end{equation}
        If $u=1$, then  \(k\equiv0\) or \(1\pmod{2 }\) and $\nu_2([k]_6)=\nu_2(k(k-1)(k-2)(k-3)(k-4)(k-5))\ge4$, thus  $t$ is odd by equation \eqref{eq:5.4}. If $u=2$, then $k\equiv0$ or $1\pmod4$ gives $\nu_2([k]_6)=\nu_2(k(k-1)(k-2)(k-3)(k-4)(k-5))\ge6$, contradicting equation \eqref{eq:5.4}. If $u\ge3$, then $k\equiv0$ or $1\pmod{2^u}$ gives $\nu_2([k]_6)=\nu_2(k(k-1)(k-2)(k-3)(k-4)(k-5))\ge u+3$, and equation \eqref{eq:5.4} gives $\nu_2(t)\le0$, hence $t$ is odd.

       (ii) Suppose that $q$ is odd. If $q\equiv3\pmod4$, then $e$ is odd. Together with $t\mid e$, we have $t$ is odd. If $q\equiv1\pmod4$, then $\nu_2((q-2)(q-3)(q-4))=1$. Since $\lambda$ is odd and $\nu_2([k]_6)\ge4$, equation \eqref{eq:5.2} gives $\nu_2(\epsilon h)\ge\nu_2(t)+3$. If $t=2^a$, then $\epsilon h\ge2^{\nu_2(\epsilon h)}\ge2^{a+3}=8t$, contradicting $\epsilon h\le6t$. Hence $t$ is not a power of $2$.
    \end{proof}

  The following estimates lead to the proof of Theorem~\ref{theorem2}. Let $\omega(\mu)=|\{l:\ l\mid \mu\}|$ with $\mu$ is a positive integer and $l$ is prime.

\begin{lemma}\label{lemma5.2}
Suppose that the Hypothesis holds. Let $\mu=\lambda/\gcd(\lambda,t),$ then $\mu\mid[k]_6$, and the following bounds hold.
\begin{enumerate}
\item[$(1)$] if $\omega(\mu)\le1$, then $\lambda\le5tk$;
\item[$(2)$] if $\lambda=mr^a$ for an odd prime $r$, then $\lambda\le5mtk$;
\item[$(3)$] if $\omega(\mu)=2$, then $\lambda\le15tk^2$;
\item[$(4)$] if $\lambda=mr^as^d$ for distinct odd primes $r,s$, then $\lambda\le15mtk^2$.
\end{enumerate}
\end{lemma}

\begin{proof}
     Let $\lambda'=\gcd(\lambda,t)$ then $\gcd(\mu,t/\lambda')=1$, thus $\mu\mid[k]_6 $ for  $\lambda\mid t[k]_6$ by equation \eqref{eq:5.2}.

	If $\mu=1$, then $\lambda=\lambda'\le t,$ thus  the lemma holds. Now let $\mu>1$ and $r$ be an odd prime such that $\nu_r([k]_6)>0,$ let $y=\nu_r([k]_6) $ and $X=\{k,k-1,\dots,k-5\}.$ Then there are at most two integers of $X$ divided by $r $ for $r$ is odd.

    If there is only one integer  $k-i (0\leq i\leq 5)$  of $X$ divided by $r,$ then  $r^y\mid (k-i), $ thus $r^{y}\le k.$  Now suppose that there are two integers $k-i,k-j(0\leq i< j\leq 5)$ of $X$   divided by $r.$  Then $r\mid (j-i),$ thus $r=3$ or $5,$ and $r^2\nmid (j-i), $ it implies that $\nu_r(k-i)=1, \nu_r(k-j)=y-1, $  or  $\nu_r(k-j)=1, \nu_r(k-i)=y-1. $  Hence $r^{y-1}\leq k,$ which leads that $r^y\le rk.$ Consequently,
	\[
		r^{\nu_r([k]_6)}\le c_rk, 
		\qquad while\
		c_3=3,\quad c_5=5,\quad c_r=1\ (r\ge7).
	\]
   
	  (1)  $\omega(\mu)\le1$ means that $\mu\le r^y$ for an odd prime $r,$  thus $\mu\leq 5 k,$ hence we have $\lambda\le5tk$.
    
      (2)  $\mu=r^{a_1}m_1$ with $\gcd(r,m_1)=1$. Since $\mu\mid r^a m$, we have $m_1\mid m$, hence $\mu\le5mk$ and $\lambda\le5mtk$. 
      
     (3)   Let $r_1,r_2$ are  the two distinct  odd primes divided $\mu,$ then $r_1 $ and  $r_2$ divides  $[k]_6.$ 
     It follows that  $\mu\le r_1^{\nu_{r_1}([k]_6)} r_2^{\nu_{r_2}([k]_6)} \le c_{r_1}c_{r_2}k^2 \le15k^2$ for $r_1\le r_2$. Hence $\lambda\le15tk^2$.
        
       (4)  $\mu=r^{a_1}s^{d_1}m_2$ with $\gcd(m_2,rs)=1$ and $m_2\mid m$, therefore $\mu\le 15 mk^2$ and $\lambda\le 15 mtk^2$.
\end{proof}

\begin{lemma}\label{lemma5.3}
    Suppose that the Hypothesis holds. If $q$ is odd and either $q\equiv1 \ (mod\ 4)$ or $K=\PGL(2,q)$. Then
$q<25t^2k.$
\end{lemma}

\begin{proof}
Let \(\sigma,\tau\in\operatorname{PGL}(2,q)\) be the fractional linear transformations on \(\mathrm{PG}(1, q)=\mathbb F_q\cup\{\infty\}\) defined by
\(\sigma(z)=-z,  \tau(z)=z^{-1},\) with the usual conventions
that $\sigma(\infty)=\infty$, $\tau(0)=\infty$, and
$\tau(\infty)=0$.  If $q $ is odd, then both \(\sigma\) and \(\tau\) are involutions, and they commute: \(\sigma\tau=\tau\sigma\). The product \(\sigma\tau:z\mapsto -z^{-1}\) is also an involution, thus \(\langle\sigma,\tau\rangle\cong C_2\times C_2\). Let $P=\langle\sigma,\tau\rangle.$ Then $P\leq K$ if  $K=\PGL(2,q).$
      If $q\equiv1\pmod4$, then $-1$ is a square in $\F_q$, and hence $P\leq \PSL(2,q)\le K$.     

	Since $P$ is abelian, $P\le C_K(P)$. Let $g\in C_K(P),$ then $g\sigma=\sigma g$, thus $g$ has the form $z\mapsto az$ or $z\mapsto a/z$ for some $a\in\F_q^\times,$  here   $a^{2}=1$  for $g\tau=\tau g .$    It implies that $g\in P,$ and then $C_K(P)=P$. Since $N_K(P)/P=N_K(P)/C_K(P)\le\Aut(P),$ it follows that
	\[
	|N_K(P)|\le |P|\,|\Aut(P)|=4\cdot6=24.
	\]
	Note that each Klein four-group  has   six ordered generating pairs, 
     and a given ordered pair can generate   one subgroup. Thus   
	$\bigl|\{Q\le H:Q\ \text{is $K$-conjugate to }P\}\bigr|\le h^{2}/6$.  Since $K	\lhd G$ and $K$ has $t$ obits on $\mathcal B,$  by Lemma \ref{lem:fix}, we obtain 
	\begin{equation}\label{eq:5.7}
		|\Fix_{\mathcal B}(P)|\le t\cdot\frac{24}{h}\cdot\frac{h^{2}}{6}=4th\le24t^{2},
	\end{equation}
    for $h\le6t$ and $\theta\le6$.

	(i) Suppose that $q\equiv1\pmod4$. Then the orbits of length $2$ of $P$ are $\{0,\infty\}$, $\{1,-1\}$ and $\{i,-i\}$, where $i\in\F_q$ satisfies $i^2=-1$. All remaining orbits are of length $4$. Let  $S\in\mathcal P^{\{6\}}$ with $S^{P}=S,$  then $S$ is either the union of the three  orbits of length $2$ or a union of one   orbit  of length $2$ and one orbit  of length $4$. Hence
	\[
		|\{S\in\mathcal P^{\{6\}}:S^{P}=S\}|
		=1+3\cdot\frac{q-5}{4}
		=\frac{3q-11}{4}.
	\]
    Let $B\in\Fix_{\mathcal B}(P)$ contain $x$ orbits of length $2$ and $y$ orbits of length $4 $ of $P$. Then $k=2x+4y$ with $0\leq x\le3$, and $|\{S\subseteq B:S\in\mathcal P^{\{6\}},\ S^{P}=S\}|=xy+\binom{x}{3}\le\frac{3k}{4}$. By Lemma~\ref{lem:2sub},   we have
	\[
	\frac{3q-11}{4}\le24t^{2}\cdot\frac{3k}{4},
	\]
	hence $q\le24t^{2}k+\frac{11}{3}<25t^{2}k$.
	
	(ii) Suppose that $q\equiv3\pmod4$. Then the   orbits of $P$ of length $2$ on $\mathcal P$ are $\{0,\infty\}$, $\{1,-1\},$  and all remaining orbits are of length $4$. Let $S\in\mathcal P^{\{6\}}$ with $S^{P}=S,$  then $S$ is a  union of one   orbit  of length $2$ and one orbit  of length $4$. Hence
	\[
		|\{S\in\mathcal P^{\{6\}}:S^{P}=S\}|
		=2\cdot\frac{q-3}{4}
		=\frac{q-3}{2}.
	\]
	Let $B\in\Fix_{\mathcal B}(P)$ contain $x$  orbits of length $2$ and $y$ orbits of length $4 $ of $P$.  Then $k=2x+4y$ with $0\leq x\le2$, and
	$|\{S\subseteq B:S\in\mathcal P^{\{6\}},\ S^{P}=S\}|=xy\le2y\le\frac{k}{2}$. By Lemma~\ref{lem:2sub},  we have
	\[
		\frac{q-3}{2}\le12t^{2}k,
	\]
	and hence $q\le24t^{2}k+3<25t^{2}k$.
\end{proof}

\begin{lemma}\label{lemma5.4}
    Suppose that the Hypothesis holds. If $q$ is odd, then $q<25t^2k$.
\end{lemma}

\begin{proof}
    By Lemma~\ref{lemma5.3}, it remains to consider the case $q\equiv3\pmod4$ with $K=\PSL(2,q)$. We distinguish two cases according to the parity of $\lambda_4$.

    (i) Suppose that $\lambda_4$ is even. Let $\rho$ be the fractional linear transformation on $\mathrm{PG}(1,q)=\F_q\cup\{\infty\}$ defined by $\rho(z)=-1/z,$ with the conventions that
$\rho(0)=\infty$ and $\rho(\infty)=0$. Then $\rho\in\PSL(2,q)$ is an involution. As $q\equiv3\pmod4$, the equation $z^2=-1$ has no solution in $\F_q$, hence $\rho$ has no fixed point. By Lemma~\ref{lemma2.10}, all involutions of $\PSL(2,q)$ are conjugate, and hence every involution $g\in K$ has no fixed point. By Lemma~\ref{lemma2.10} and \cite[Lemma~10]{CMOT}, $C_K(g)$ is dihedral of order $q+1$ and transitive on $\mathrm{PG}(1,q)$. Thus $C_K(g)$ is transitive on the orbits of length $2$ on $\mathcal{P}$. Since $C_K(g)\le C_{\Aut(\mathcal D)}(g)$, the group $C_{\Aut(\mathcal D)}(g)$ is also transitive on these orbits.
    
    Let $f=|\Fix_{\mathcal B}(g)|$ and $n=\lfloor v/2\rfloor,$ then $n$ is even and $n>4$. Since $K	\lhd G$ and $K$ has $t$ obits on $\mathcal B,$  by Lemma \ref{lem:fix}, we obtain $f\le t(q+1)=2tn$. By Lemma~\ref{lemma2.8}, we have
	\[
	\frac{q+1}{2}-2\le\frac{f\lfloor k/2\rfloor}{(q+1)/2}\le tk ,
	\]
	hence  $q\le2tk+3<25t^{2}k$. 

    (ii) Suppose that $\lambda_4$ is odd. Let $P$ be a Klein four-subgroup of $K$. Every nonidentity element of $P$ has no fixed point. Then $P_\alpha=1$ for every $\alpha\in\mathcal P$. By the orbit-stabilizer theorem, we have $|\alpha^P|=|P|/|P_\alpha|=4$. It implies that every orbit of $P$ on $\mathcal P$ has length $4$, and there are $(q+1)/4$ such orbits. Each of them is contained in $\lambda_4$ blocks.

    Since $\lambda_4$ is odd, every orbit of $P$ is contained in a $P$-fixed block. Let $\overline{\F_q}$ be the algebraic closure of $\mathrm{F_q}$. Then \(P\) is conjugate to \(P_0=\langle\sigma,\tau\rangle\) in $\mathrm{PGL}(2,\overline{\F_q})$. The calculation in the proof of Lemma~\ref{lemma5.3} gives $C_{\PGL(2,\overline{\F}_q)}(P_0)=P_0$, and conjugating yields $C_{\PGL(2,\overline{\F}_q)}(P)=P$. Since $P$ is abelian, we have $P\le C_K(P)\le C_{\PGL(2,q)}(P)\le C_{\PGL(2,\overline{\F}_q)}(P)=P$, hence $C_K(P)=P$. As $N_K(P)/P=N_K(P)/C_K(P)\le \Aut(P)$, it follows that
    \[
    |N_K(P)|\le |P|\,|\Aut(P)|=4\cdot6=24.
    \]

    Note that each Klein four-group has six ordered generating pairs, and a given ordered pair can generate one subgroup. Thus $\bigl|\{Q\le H:Q\ \text{is $K$-conjugate to }P\}\bigr|\le h^{2}/6$. Since $K	\lhd G$ and $K$ has $t$ obits on $\mathcal B,$  by Lemma \ref{lem:fix}, we obtain
    \[
    |\Fix_{\mathcal B}(P)|\le t\cdot\frac{24}{h}\cdot\frac{h^{2}}{6}=4th\le12t^{2}.
    \]
    Let $ \Lambda=\{(\Delta,B):\Delta\text{ is an orbit of }P,\ B\in\Fix_{\mathcal B}(P),\ \Delta\subseteq B\}$. Counting according to $\Delta$ gives $| \Lambda|\ge(q+1)/4$. On the other hand, counting according to $B$ gives $| \Lambda|=|\Fix_{\mathcal B}(P)|\cdot\frac{k}{4}\le3t^2k$. Hence
    \[
    \frac{q+1}{4}\le|\Fix_{\mathcal B}(P)|\cdot\frac{k}{4}\le3t^{2}k,
    \]
    thus $q<25t^{2}k$.
\end{proof}

\begin{lemma}\label{lemma5.5}
	Suppose that the Hypothesis holds and that $q$ is even. If $\lambda_4$ is even, then $q\le2tk+4$. If $\lambda_4$ is odd, then $q\le36t^{3}+2$.
\end{lemma}

\begin{proof}
    Let $\sigma_a\in\PGL(2,q)$ be the fractional linear transformation on $\mathrm{PG}(1,q)=\F_q\cup\{\infty\}$ defined by $\sigma_a(z)=z+a$ for $a\in\F_q$, and put $U=\{\sigma_a:a\in\F_q\}$. Then $|U|=q$ and $U\cong\F_2^e$. 

	(i) Suppose that $\lambda_4$ is even. Let $g$ be an involution of $K$. Since $q$ is even, $K=\PSL(2,q)$, and $\sigma_1$ is an involution. By Lemma~\ref{lemma2.10}, all involutions of $\PSL(2,q)$ are conjugate, and therefore we may assume $g=\sigma_1$. The same lemma shows that $C_K(g)$ is a Sylow $2$-subgroup. Because $|K|=q(q^2-1)$ and $q^2-1$ is odd, it follows that $|C_K(g)|=q$. Moreover, $g\in U$ and $U$ is abelian imply $U\le C_K(g)$, and hence $C_K(g)=U$.
    
    Let $\{z,z+1\}$ and $\{w,w+1\}$ be two orbits of length $2$ on $\mathcal{P}$, where $z,w\in\F_q$. Then $\sigma_{w-z}$ maps the first orbit to the second. Hence $U=C_K(g)$ is transitive on the orbits of length $2$ on $\mathcal{P}$. Since $C_G(g)\le C_{\Aut(\mathcal D)}(g)$, the group $C_{\Aut(\mathcal D)}(g)$ is also transitive on these orbits. Let $f=|\Fix_{\mathcal B}(g)|$. Since $K\lhd G$ and $K$ has $t$ obits on $\mathcal B,$ by Lemma~\ref{lem:fix}, we obtain $f\le tq$. Let $n=\lfloor v/2\rfloor$, then $n$ is even and $n>4$. Since $\lambda$ is odd and $\lambda_4$ is even, Lemma~\ref{lemma2.8} gives
	\[
		n-2\le\frac{f\lfloor k/2\rfloor}{n}\le\frac{tq\lfloor k/2\rfloor}{n}\le tk,
	\]
	thus $q\le2tk+4$.
	
	(ii) Suppose that $\lambda_4$ is odd. Let $\mathcal X$ be the set of Klein four-subgroups of $U$. The elements of $\mathcal X$ are the two-dimensional $\F_2$-subspaces of $U$, therefore
	\[
	|\mathcal X|=\frac{(q-1)(q-2)}{6}.
	\]
    Every $X\in\mathcal X$ has the unique fixed point $\infty$. Hence $X^g\in\mathcal X$ implies $\infty^g=\infty$, and therefore $g\in K_\infty$. Since \(X\le U\trianglelefteq K_\infty\) and \(U\) is abelian, we have \(X^u=X\) for every \(u\in U\). Thus \(K_\infty\) acts on \(\mathcal X\) through \(K_\infty/U\cong\F_q^\times\). Let $I=\{Q^K:Q\in\mathcal X\}$ and $\mathcal C\in I$. The sets $\mathcal C\cap\mathcal X$ are pairwise disjoint and have union $\mathcal X$, thus $\mathcal X=\bigcup_{\mathcal C\in I}(\mathcal C\cap\mathcal X)$. For any $P\in\mathcal C\cap\mathcal X$, every $Y\in\mathcal C\cap\mathcal X$ satisfies $Y=P^g$ for some $g\in K_\infty$. Hence $\mathcal C\cap\mathcal X\subseteq P^{K_\infty}\subseteq\mathcal X$. Together with $|K_\infty/U|=q-1$, this gives $|\mathcal C\cap\mathcal X|\le|P^{K_\infty}|\le q-1$. Summing over all $\mathcal{C} \in I$, we obtain
		\[
		\frac{(q-1)(q-2)}{6}=|\mathcal X|
		=\sum_{\mathcal C\in I}|\mathcal C\cap\mathcal X|
		\le(q-1)|I|,
		\]
	thus $|I|\ge(q-2)/6$.
    
    Since $P\in\mathcal X$, we have $P\le U$. Every nonidentity element of $U$ is a translation and has no fixed point in $\F_q$, then $P$ fixes $\infty$ and every other orbit of $P$ has length $4$. Each point-orbit of $P$ of length $4$ is contained in $\lambda_4$ blocks. Since $\lambda_4$ is odd, one such orbit lies in a $P$-fixed block $B_0$, hence $P\le K_{B_0}$. Let $\Omega=\{\Omega_1,\ldots,\Omega_t\}$ be the set of $K$-orbits on $\mathcal B$. For each $1\le i\le t$, choose a representative $B_i\in\Omega_i$ and put $H_i=K_{B_i}$, and hence $|H_i|=h$. Since $B_0\in\Omega_i$ for some $i$, there exists $c\in K$ with $B_0^c=B_i$. Then $P\le K_{B_0}$ gives $P^c\le K_{B_i}=H_i$. Thus every $\mathcal C\in I$ has a member $Q$ such that $Q\le H_i$ for some $i\in\{1,\ldots,t\}$.
    
    Note that every Klein four-subgroup has six ordered generating pairs, and a given ordered pair can generate one subgroup. Thus $\bigl|\{Q\le H_i: Q\cong C_2^2\}\bigr|\le h^{2}/6$. Hence
	\[
	|I|\le\sum_{i=1}^t|\{Q\le H_i:Q\cong C_2^2\}|
	\le\frac{th^2}{6}.
	\]
	Together with $|I|\ge(q-2)/6$, we have
	\[
	\frac{q-2}{6}\le|I|\le\frac{th^2}{6}.
	\]
	Since $\theta\le6$, we have $h\le6t$, and hence $q\le36t^3+2$.
\end{proof}

\begin{proposition}\label{pro5.6}
    Suppose that the Hypothesis holds and $\mu=\lambda/\gcd(\lambda,t) .$ Then $\lambda> 10000tk^2$ and $\omega(\mu)\ge3$.
\end{proposition}

\begin{proof}
    Suppose that $\lambda\le 10000tk^2$. Since $k>10000$, we have $[k]_6> (k/k')^6,$ here $k'=\frac{1001}{1000}$. By Lemma~\ref{lem:rcw}, we have 
    \[
    k^4<60000k'^6tq^3<60361tq^3.
    \]
    Thus 
    \begin{equation*}
        k\le U(q,t):=\min\{q-6, (60361tq^3)^{\frac{1}{4}}\}.
    \end{equation*}
    If $q$ is odd, then $q<25t^2k<25t^2(60361tq^3)^{\frac{1}{4}}$ by Lemma~\ref{lemma5.4}. Hence 
    \[
    q<60361\cdot25^4t^9=23578515625t^9.
    \]
    If $q$ is even and $\lambda_4$ is even, then $q\le 2tk+4<3tk< 3t(60361tq^3)^{\frac{1}{4}}$ according to Lemma~\ref{lemma5.5}. Hence
    \[
    q<60361\cdot 3^4t^5=4889241t^5.
    \]

    If $q$ is even and $\lambda_4$ is odd. By Lemma~\ref{lemma5.5}, we have
    $q\le 36t^3+2$. 

     According to Lemma~\ref{lemma5.1}, a quick computer check shows  that there is no triple \((q,t,k)\) satisfying the conditions in Lemma~\ref{tkq} in either case.

    Hence $\lambda> 10000tk^2$. If $\omega(\mu)\le2$, Lemma~\ref{lemma5.2} gives $\lambda\le15tk^2$, a contradiction.
\end{proof}

\noindent\textbf{\bf Proof of Theorem \ref{theorem2}.} According to Theorem \ref{theorem1}, the Hypothesis holds.  Then Lemma~\ref{lemma5.1} gives $t\ge3$, and Proposition~\ref{pro5.6} gives $\lambda>10000tk^2$. Since $k>10000$, we have
\[
\lambda>3\cdot10^{12}.
\]
This proves (i).

In case (ii), Lemma~\ref{lemma5.2}(2) gives $\lambda\le5mtk\le10^8tk<10^4tk^2$, contradicting Proposition~\ref{pro5.6}. 

In case (iii), Lemma~\ref{lemma5.2}(4) gives $\lambda\le15mtk^2\le9975tk^2<10^4tk^2$, again contradicting Proposition~\ref{pro5.6}.
$\hfill\square$

\section{Proof of Theorem \ref{theorem3}}

We retain the notation and hypotheses of Section~4. We first study the field automorphisms under the condition $t\nmid\lambda$. Put $N=\PSL(2,q)$ and $D(q)=(q-2)(q-3)(q-4)$.

\begin{lemma}\label{lemma6.1} Suppose that the Hypothesis holds
  and let $\Omega$ be the set of $K$-orbits of blocks. Let $y\in G$ stabilize a $6$-subset $S$. If every orbit of $\langle y\rangle$ on $\Omega$ has length $m$, then $m\mid\lambda$.
	In particular, suppose that $g\in G$ induces a $t$-cycle on $\Omega$.    If $y$ stabilizes a $6$-subset and induces the same permutation of $\Omega$ as $g^j$  for a positive integer $j$, then
	\[
	\frac{t}{\gcd(t,j)}\mid\lambda.
	\]
\end{lemma}

\begin{proof}
	Let $\mathcal B_S=\{B\in\mathcal B:S\subseteq B\}$. Then $|\mathcal B_S|=\lambda$. Since $S^y=S,$   then $\mathcal B_S^y=\mathcal B_S,$ thus $\mathcal B_S$ is an union of orbits of $\langle y\rangle$ on $ \mathcal B.$  Let $\mathcal O=\{B,B^y,\dots,B^{y^{\ell-1}}\}$ be an orbit of $\langle y\rangle$ on $\mathcal B_S$, where $|\mathcal{O}|=\ell$. Since $K\triangleleft G$, we have $(B^{y^i})^K=(B^K)^{y^i}$ for $0\le i\le\ell-1.$ It implies that $\{B^K,(B^K)^y,\dots,(B^K)^{y^{\ell-1}}\}$ is fixed by $\langle y\rangle,$  and then it is a union of orbits of $\langle y\rangle$ on    $\Omega$, thus $m\mid\ell,$ hence $m\mid \lambda.$  
	
	For the second assertion, since $g\in G$ induces a $t$-cycle on $\Omega$ and $|\Omega|=t$, then the group $\langle g^j\rangle$ has $\gcd(t,j)$ orbits of length $t/\gcd(t,j)$ on $\Omega$. Since $y$ and $g^j$ induce the same permutation of $\Omega$,  then $\langle y\rangle$  has $\gcd(t,j)$ orbits of length $t/\gcd(t,j)$ on $\Omega$. The first assertion gives $\frac{t}{\gcd(t,j)}\mid\lambda.$
\end{proof}

  Let $\varphi$ be the permutation of
$\mathrm{PG}(1,q)=\F_q\cup\{\infty\}$ induced by the
Frobenius automorphism of $\F_q$, defined by
$\varphi(z)=z^p$ for $z\in\F_q$ and
$\varphi(\infty)=\infty$. Then $\langle\varphi\rangle$ has order $e$, and $\PGL(2,q)/N\cong C_2$. If $G$ contains $\PGL(2,q)$, then
\[
	G=\PGL(2,q)\rtimes\langle\varphi^s\rangle,\qquad s\mid e.
\]
If $G$ does not contain $\PGL(2,q)$ and $q\equiv3\pmod4$, then $e$ is odd. In this case the image of $G/N$ in $\PGL(2,q)/N$ is trivial, and hence
\[
	G=\PSL(2,q)\rtimes\langle\varphi^s\rangle,\qquad s\mid e.
\]
In the remaining case, $q$ is an odd square and
\[
	G=M(s,q)=\langle N,\delta\varphi^s\rangle,\qquad s\mid e/2,
\]
where $\delta$ is the map on $\mathrm{PG}(1,q)$ defined by $\delta(z)=az$ for $z\in\F_q$ and $a\in\F_q^\times$ a nonsquare. This description and the pure-field triple stabilizer are given in \cite[Theorem~2.1 and Corollary~2.2]{GPZ}. To see why it applies here, when $q\equiv1\pmod4$ the set stabilizer of $\{\infty,0,1\}$ in $\PGL(2,q)$ lies in $N$. Thus the two $N$-orbits on ordered triples remain distinct on unordered triples. Field automorphisms preserve them. A $3$-homogeneous overgroup must therefore contain a diagonal-field element, which interchanges the two ordered-triple orbits and makes the group $3$-transitive. The cited description applies.

\begin{lemma}\label{lemma6.2} Suppose that the Hypothesis holds. 
	If $q$ is an odd square and $G=M(s,q)$ , then $t$ is even and $t/2\mid\lambda$.
\end{lemma}

\begin{proof}
	Here $K=N$. Let $g=\delta\varphi^s$, where $\delta(z)=az$  for $z\in\F_q,$  and $a\in\F_q^\times$ is a nonsquare. A direct computation gives $g^2(z)=a^{1+p^s}z^{p^{2s}}$. Since $1+p^s$ is even, $a^{1+p^s}$ is a square. Set \(h:z\mapsto a^{1+p^s}z\). Then \(h\in N\) and \(g^2=h\varphi^{2s}\). Consequently \(g^2N=\varphi^{2s}N\), hence \(\varphi^{2s}=h^{-1}g^2\in G\). Let $G_0=N\rtimes\langle\varphi^{2s}\rangle$. Then $g^2\in G_0$. In the quotient by $\PGL(2,q)$, $g$ maps to $\varphi^s$ and $G_0$ maps into $\langle\varphi^{2s}\rangle$. Since $e/s$ is even, $\varphi^s\notin\langle\varphi^{2s}\rangle$. Hence $g\notin G_0$. Since $G=\langle N,g\rangle$, we have $[G:G_0]=2$.
	
	Since $q$ is an odd square, $q\equiv1\pmod4$, so $-1$ is a square in $\F_q$. The transposition $z\mapsto1-z$ lies in $N$. Hence the setwise stabilizer of $T_0=\{\infty,0,1\}$ in $\PGL(2,q)$ lies in $N$, and therefore $T_0^\delta\notin T_0^N$. Since $[\PGL(2,q):N]=2$ and $\PGL(2,q)$ is transitive on the $3$-subsets, $N$ has at most two orbits on the $3$-subsets. Hence these orbits are
	\[
	\mathcal O_0=T_0^N,\qquad \mathcal O_1=(T_0^\delta)^N.
	\]
	The automorphism $\varphi^{2s}$ preserves both orbits. Therefore $G_0$ has two orbits on the $3$-subsets and is not $3$-homogeneous. Thus $G_0$ is not block-transitive. The group $G_0$ has at least two orbits on blocks. Since $G$ is transitive on blocks, $G$ permutes the orbits of $G_0$ on blocks. Also $[G:G_0]=2$,  then $G_0$ has exactly two block orbits. Since $N\trianglelefteq G$, $g$ sends $N$-orbits to $N$-orbits. Hence the two $G_0$-orbits of length $t/2$  contain the same number of $N$-orbits. Thus $t$ is even.
	
	Since $G$ is block-transitive, $g$ induces a $t$-cycle on the $N$-orbits of blocks. Hence $\varphi^{2s}$ induces its square. Since $\varphi^{2s}$ fixes $\mathrm{PG}(1,p^{2s})$ pointwise, it fixes at least ten points. Then $\varphi^{2s}$ stabilizes a $6$-subset. Since $t$ is even, Lemma~\ref{lemma6.1} gives $t/2\mid\lambda$ for $j=2$.
\end{proof}

\begin{lemma}\label{lemma6.3} Suppose that the Hypothesis holds and
	 $G=K\rtimes\langle\varphi^s\rangle$, where   $s\mid e$, and that $t\nmid\lambda$. Then there are a prime $\ell\ge7$ and integers $1\le j\le m$ such that $t=\ell^j,$ and one of the following holds.
	  \begin{itemize}
        \item [$(1)$] $p=2,$ $e=\ell^m$ or $2\ell^m,$  
        \item [$(2)$] $p=3$ and $e=\ell^m.$ 
    \end{itemize}
	Moreover, $\ell^{j-1}\mid\lambda$.
\end{lemma}

\begin{proof}
	Write $e'=e/s$ and $q_0=p^s$. The fixed points of $\varphi^s$ are $\mathrm{PG}(1,q_0)=\F_{q_0}\cup\{\infty\}$. Hence $\varphi^s$ has $q_0+1$ fixed points. The element $\varphi^s$ induces a $t$-cycle on the $K$-orbits of blocks. If $q_0+1\ge6$, six fixed points of $\varphi^s$ form a $\varphi^s$-invariant $6$-subset $S$. By Lemma~\ref{lemma6.1}, we have $t\mid\lambda$, a contradiction. Hence $q_0+1<6$, and therefore $q_0\in\{2,3,4\}$.
	
	We first consider $q_0=3$ or $4$. Suppose that $e'$ has a prime divisor $d\in\{2,3,5\}$. Then $\F_{q_0^d}\subseteq\F_q$. For $\alpha\in\F_{q_0^d}\setminus\F_{q_0}$, we have $\alpha^{(\varphi^s)^d}=\alpha^{q_0^d}=\alpha$ and $\alpha^{q_0}\ne\alpha$. Since $d$ is prime, the $\varphi^s$-orbit of $\alpha$ has length $d$. As $q_0=3$ or $4$, there are at least four fixed points. This orbit together with $6-d$ fixed points forms a $\varphi^s$-invariant $6$-subset. Lemma~\ref{lemma6.1} gives $t\mid\lambda$, a contradiction. Thus $\gcd(e',30)=1$.
	
	Now we consider $q_0=2$. Then $p=2$, $s=1$, and $\varphi^s$ acts as $z\mapsto z^2$. The same argument as above, excludes $3\mid e'$ and $5\mid e'$. If $4\mid e'$, then $\F_4\subseteq\F_{16}\subseteq\F_q$. The set $\F_4\setminus\F_2$ is a $2$-orbit of $\varphi^s$, and $\F_{16}\setminus\F_4$ contains a $4$-orbit. Their union is a $\varphi^s$-invariant $6$-subset. By Lemma~\ref{lemma6.1}, we have $t\mid\lambda$, a contradiction. Thus \(v_2(e')\le 1\).
	
	Since $t\mid e'$ and $t>1$, these restrictions and Lemma~\ref{lemma5.1} show that $e'$ has an odd prime divisor. Suppose that it has two distinct odd prime divisors $\ell_1,\ell_2$. For each $i$, $(\varphi^s)^{\ell_i}$ has $q_0^{\ell_i}+1$ fixed points. Since $q_0^{\ell_i}+1\ge2^3+1=9\ge6$, it stabilizes a $6$-subset. Thus Lemma~\ref{lemma6.1} gives
	\[
		\frac{t}{\gcd(t,\ell_i)}\mid\lambda\qquad(i=1,2).
	\]
	Since $t\nmid\lambda$, both $\ell_1$ and $\ell_2$ divide $t$. Hence $\gcd(t,\ell_i)=\ell_i$, and the least common multiple of $t/\ell_1$ and $t/\ell_2$ is $t$. Both divide $\lambda$, hence $t\mid\lambda$, a contradiction.
	
	Thus $e'$ has a unique odd prime divisor $\ell\ge7$. The stated forms of $e$ follow from the possibilities for $q_0$ and the $2$-part of $e'$. If $p=2$, then $t$ is odd by Lemma~\ref{lemma5.1}. If $p=3$, then $e'$ is odd. In either case, $t=\ell^j$ with $1\le j\le m$. Finally, $(\varphi^s)^\ell$ fixes $\mathrm{PG}(1,q_0^\ell)$ pointwise, which has $q_0^\ell+1\ge2^7+1>6$ points. Thus it stabilizes a $6$-subset. Lemma~\ref{lemma6.1} gives $\ell^{j-1}\mid\lambda$.
\end{proof}

\begin{lemma}\label{lemma6.4} Suppose that the Hypothesis holds and
	  $\gcd(\lambda,t)=1$. Then there are a prime $\ell\ge7$ and integers $1\le j\le m$ such that $t=\ell^j,$  and one of the following holds.
	
    \begin{itemize}
        \item [$(1)$] $p=2,$ $e=\ell^m$ or $2\ell^m,$  
        \item [$(2)$] $p=3$ and $e=\ell^m.$ 
    \end{itemize}
 
\end{lemma}

\begin{proof}
	If $G=M(s,q)$, then Lemma~\ref{lemma6.2} gives $t/2\mid\lambda$ and $t$ is even. Since $\gcd(\lambda,t)=1$, we have $t/2\mid \gcd(\lambda,t)$, which forces $t=2$, contrary to Lemma~\ref{lemma5.1}. Thus $G=K\rtimes\langle\varphi^s\rangle$.
	
	If $t\mid \lambda$. Since $t>1$ and $\gcd(\lambda,t)=1$, we have $\gcd(\lambda,t)>t>1$, a contradiction. Then $t\nmid\lambda$. Lemma~\ref{lemma6.3} gives $t=\ell^j$ and $\ell^{j-1}\mid\lambda$. If $j>1$, then $\ell$ divides both $t$ and $\lambda$, contradicting $\gcd(\lambda,t)=1$. Hence $j=1$. Lemma~\ref{lemma6.3} gives the stated forms of $e$.
\end{proof}

\begin{lemma}\label{lemma6.5} Suppose that the Hypothesis holds and
  $\gcd(\lambda,t)=1$ with $3\nmid\lambda$. Let $\ell$ and $m$ be as in Lemma~\ref{lemma6.4}, and put $H=K_B$. Then $t=\ell\ge7$, and one of the following possibilities occurs:
\begin{itemize}
		\item[$(1)$] $K=\PGL(2,2^{\ell^m})$ or $\PGL(2,2^{2\ell^m}),$ $H= S_3 $, and $\epsilon h=6,$
		\item[$(2)$]  $K=\PSL(2,3^{\ell^m})$  $H= A_4 $, and $\epsilon h=24,$
        \item[$(3)$] $K=\PGL(2,3^{\ell^m})$   $H= S_5 $, and $\epsilon h=24.$
	\end{itemize}
	Moreover, $q\le tk+4$ if $q$ is even, and $q+1\le tk$ if $q$ is odd.
\end{lemma}

\begin{proof}
    Let $g\in K$ be an involution. Then $g$ has at most two fixed points on $\mathcal{P}$ and all remaining orbits have length $2$.

	For an involution of $G$ must stabilize  a $6$-subset of $\mathcal{P}$, then $2\mid h$ by Lemma~\ref{lem:2sub}. An element of order $3$ has at most two fixed points and has at least two  orbits  on $ \mathcal{P}$ of length $3$, then there is a   $6$-subset of $\mathcal{P}$ fixed by the element of order $3$. Its action on the $\lambda$ blocks through this set has a fixed block, for $3\nmid\lambda$. Consequently $3\mid h$.
	
	Suppose first that $q$ is even. If $\lambda_4$ is odd, Lemma~\ref{lemma5.5} gives $q\le36t^3+2$. According to Lemma~\ref{lemma5.1}, a quick computer check shows that there  no triple \((q,t,k)\) satisfying satisfying the divisibility conditions in Lemma~\ref{tkq}. Hence $\lambda_4$ is even. Write $h_2=2^u$. A Sylow $2$-subgroup of $H$ is conjugate to a translation subgroup. Thus
	\[
		k\equiv0\ \text{or}\ 1\pmod{2^u},\qquad \nu_2([k]_6)=u+3,
	\]
	where the equality follows from equation~\eqref{eq:5.2}, because $t$ and $\lambda$ are odd. If $u=2$, the congruence for $k$ gives $\nu_2([k]_6)\ge6$, a contradiction. If $u\ge3$, let $n=k$ or $k-1$, according as $k\equiv0$ or $1\pmod{2^u}$. The other even factors in $[k]_6$ have total $2$-adic valuation $3$. Hence $\nu_2(n)=u$ and $\nu_2([k]_4)=u+1$. Since
	\[
		\lambda_4=\frac{t[k]_4}{h(q-2)},
	\]
	we obtain $\nu_2(\lambda_4)=0$, again a contradiction. Therefore $h_2=2$.
	
	We use the subgroup classification up to isomorphism in \cite[Theorem~A.1]{GZ}. In the point-stabilizer case, the Sylow $2$-subgroup of $H$ is normal. Since it has order $2$, it is central, so $H$ lies in the centralizer of an involution of $K$. This centralizer is a $2$-group, forcing $h=2$, contrary to $3\mid h$. The groups $A_4$ and $A_5$ have Sylow $2$-subgroups of order $4$, and $S_4$ does not occur in characteristic $2$. A subfield subgroup $\PSL(2,2^d)$ has Sylow $2$-subgroups of order $2^d$, so only $d=1$ remains, giving $S_3$.
	
	A cyclic possibility has odd order or order $2$, contrary to $6\mid h$. It remains to consider a dihedral subgroup of order $2d$, with $d\mid q-1$ or $q+1$. Here $3\mid d$ and $d\le3\ell$. If $q=2^{\ell^m}$, then $d\mid q+1$ and $\nu_3(q+1)=1$. If $q=2^{2\ell^m}$, then $d\mid q-1$ and $\nu_3(q-1)=1$. In either case an odd prime $r\ne3$ dividing $d$ has multiplicative order $\operatorname{ord}_r(2)$ divisible by $\ell$: that order divides $2\ell^m$, and orders $1$ and $2$ give no such $r$. Hence $r\equiv1\pmod{2\ell}$, so $r\ge2\ell+1$. This would imply $d\ge3r>3\ell$. Thus $d=3$, and $H\cong S_3$.
	
	Now suppose that $q=3^{\ell^m}$. Then $q\equiv3\pmod8$ and $q\equiv\pm2\pmod5$. We first show that a subgroup $H_0\le\PSL(2,q)$ with $6\mid|H_0|$ and $|H_0|\le3\ell$ must be $A_4$. Point stabilizers have odd order, and no cyclic or dihedral subgroup has order divisible by $6$, so these possibilities are excluded. The groups $S_4$ and $A_5$ do not occur, by the displayed congruences. In the subgroup classification, a subfield group larger than $\PSL(2,3)$ has field order at least $3^\ell$ and hence order greater than $3\ell$. There is no $\PGL(2,3^d)$ subfield subgroup, since the extension degree $\ell^m$ is odd. Thus $H_0\cong A_4$.
	
	If $K=\PSL(2,q)$, take $H_0=H$. Suppose instead that $K=\PGL(2,q)$. Recall that $\sigma(z)=-z$ and $\tau(z)=1/z$ with $z\in \mathrm{PG}(1,q)$. The Klein four-group $P_0=\langle \sigma,\ \tau\rangle$ has orbits of length $2$ on $\mathcal{P}$, namely $\{0,\infty\}$ and $\{1,-1\}$. All remaining orbits of length $4$. It stabilizes a $6$-subset, so a conjugate of $P_0$ lies in $H$. Moreover $P_0$ is not contained in $\PSL(2,q)$. It follows that
	\[
		H_0=H\cap\PSL(2,q),\qquad |H:H_0|=2,\qquad 6\mid|H_0|,\qquad |H_0|\le3\ell.
	\]
	The preceding paragraph gives $H_0\cong A_4$ and $h=24$. Let $P=O_2(H_0)$. The centralizer of $P$ in $\PGL(2,q)$ is $P$, and an element of order $3$ in $H_0$ permutes the three nonidentity elements of $P$. Thus $C_{\PGL(2,q)}(H_0)=1$. Conjugation embeds $H$ in $\Aut(A_4)\cong S_4$, and equality of orders gives $H\cong S_4$. This proves the table.
	
	Choose $B_1=B,B_2,\dots,B_t$, one from each $K$-orbit, and let $H_i=K_{B_i}$. The preceding argument applies to every $H_i$. We apply Lemma~\ref{lem:fix} separately to these orbits.
	
	For even $q$, let $g\in K$ be an involution. Its centralizer has order $q$, and each $H_i\cong S_3$ contains three involutions, all $K$-conjugate to $g$. Thus $g$ fixes exactly $q/2$ blocks in each $K$-orbit, and $tq/2$ blocks in total. Applying Lemma~\ref{lem:fix} gives
	\[
		\frac q2-2\le t\lfloor k/2\rfloor\le\frac{tk}{2},
	\]
	which proves the first inequality in Lemma~\ref{lemma6.5}.
	
	For odd $q$, let $g\in N=\PSL(2,q)$ be an involution. In either case for $K$, each $H_i$ has exactly three involutions in $N$, all $K$-conjugate to $g$. Since its centralizer has order $q+1$ in $\PSL(2,q)$ and $2(q+1)$ in $\PGL(2,q)$, it fixes exactly $(q+1)/4$ blocks in each $K$-orbit, and $t(q+1)/4$ blocks in total. If $\lambda_4$ is even, Lemma~\ref{lem:fix} yields
	\[
		\frac{q+1}{2}-2\le\frac{tk}{4},\qquad q\le\frac{tk}{2}+3<tk-1.
	\]
	
	Finally, suppose that $\lambda_4$ is odd. Let $P$ be the normal Klein four-subgroup of $H\cap N$. It is the only Klein four-subgroup of $H$ whose three involutions are nonsplit. Since $C_{\PGL(2,q)}(P)=P$, we have $|N_K(P)|\le24$. If $K=\PSL(2,q)$, then $H\le N_K(P)$ has order $12$, while the $2$-part of $|K|$ is $4$; hence $N_K(P)=H$. If $K=\PGL(2,q)$, the same conclusion follows from $h=24$. In every $H_i$, the unique Klein four-subgroup whose three involutions are nonsplit is a Sylow $2$-subgroup of $N$, and hence is $K$-conjugate to $P$. Lemma~\ref{lem:fix} gives exactly one $P$-fixed block in each $K$-orbit, and therefore exactly $t$ in total. Every orbit of $P$ has length $4$ and lies in a $P$-fixed block because $\lambda_4$ is odd. Thus $q+1\le tk$, as required.
\end{proof}

\begin{corollary}\label{corollary6.6} Suppose that the Hypothesis holds and
  $\lambda=rsu$ for distinct odd primes $r<s<u$ with   $3\nmid\lambda$. Then
		$q<7rt^3$ if $q$ is even, and $q<25rt^3$ if $q$ is odd.
	Moreover,
    \begin{itemize}
        \item [$(1)$] $k^4<\frac{7r}{t}D(q)$ if $q$ is even,
        \item [$(2)$] $k^4<\frac{25r}{t}D(q)$ if $q$ is odd.
    \end{itemize}
	 
\end{corollary}

\begin{proof}
	Proposition~\ref{pro5.6} gives $\gcd(\lambda,t)=1$, then $\lambda\mid[k]_6$ and $\lambda\le rk^2$. Let $\alpha=1001/1000$ and $\beta=999/1000$. Since $k>10000$, equation~\eqref{eq:5.2} and Lemma~\ref{lemma6.5} give
	\[
		k^4<\frac{6\alpha^6r}{t}D(q)\quad(q\ \text{even}),\qquad
		k^4<\frac{24\alpha^6r}{t}D(q)\quad(q\ \text{odd}).
	\]
	These imply the stated bounds for $k$. Since $D(q)<q^3$, in even characteristic, $q-4>\beta q$, so Lemma~\ref{lemma6.5} gives
	\[
		q<\frac{6\alpha^6}{\beta^4}rt^3<7rt^3.
	\]
	In odd characteristic, $q<tk$, and consequently
	 $ q<24\alpha^6rt^3<25rt^3.$
\end{proof}

\begin{proof}[\bf{Proof of Theorem~\ref{theorem3}}] 
 According to Theorem \ref{theorem1}, the Hypothesis holds. By Proposition~\ref{pro5.6}, the reduced index $\mu=\lambda/\gcd(\lambda,t)$ has at least three distinct prime divisors. Since $\lambda=rsu$ is squarefree, this forces $\gcd(\lambda,t)=1$. Lemma~\ref{lemma6.4} gives $t=\ell\ge7,$ $p=2$ or $3,$ and the stated prime-power forms of $e$.
	
	Each of $r,s,u$ divides $[k]_6$ and hence is at most $k$, so $\lambda\le rk^2$. If $r\le70000$, then
	\[
		\lambda\le70000k^2\le10000tk^2,
	\]
	contrary to Proposition~\ref{pro5.6}. We may therefore assume $r>70000$, so $3\nmid\lambda$. By Corollary~\ref{corollary6.6},  a quick computer check shows  that there is no triple \((q,t,k)\) satisfying the conditions in Lemma~\ref{tkq} in either case when
     $r\le10^{12} .$ 
\end{proof}

\end{document}